\documentclass[preprint,nopreprintline,11pt]{elsarticle}
\usepackage[a4paper,margin=2.5cm]{geometry}
\usepackage[T1]{fontenc}
\usepackage[utf8]{inputenc}
\IfFileExists{lmodern.sty}{\usepackage{lmodern}}{}
\usepackage{amsmath,amssymb,amsthm}
\usepackage[expansion=false]{microtype}
\usepackage{xcolor}
\usepackage{hyperref}
\hypersetup{colorlinks=true,linkcolor=blue!70!black,citecolor=green!45!black,
  urlcolor=blue!60!black,pdftitle={The Most Frequent Oriented Hamiltonian Path in a Transitive Tournament},
  pdfauthor={Salman Ghazal}}
\newtheorem{theorem}{Theorem}
\newtheorem{lemma}[theorem]{Lemma}
\newtheorem{proposition}[theorem]{Proposition}
\newtheorem{corollary}[theorem]{Corollary}
\newtheorem{conjecture}[theorem]{Conjecture}
\theoremstyle{definition}
\newtheorem{definition}[theorem]{Definition}
\newtheorem{remark}[theorem]{Remark}

\newcommand{\F}{\mathcal{F}}
\newcommand{\TT}{\mathit{TT}}

\journal{Discrete Mathematics}

\begin{document}

\begin{frontmatter}

\title{The Most Frequent Oriented Hamiltonian Path in a Transitive Tournament}

\author[aum]{Salman Ghazal}
\ead{salman.ghazal@aum.edu.kw}
\affiliation[aum]{organization={College of Engineering and Technology, American University of the Middle East},
            city={Egaila 54200},
            country={Kuwait}}

\begin{abstract}
Let $\TT_n$ be the transitive tournament on $n$ vertices. In 2022, El~Sahili and Ghazo~Hanna conjectured
which type of oriented Hamiltonian path occurs most often in $\TT_n$ when paths are counted as
subgraphs: the antidirected path when $n$ is even, and the path whose blocks have lengths
$1,2,1,\dots,1$ when $n$ is odd. We prove this conjecture and show that these maximizers are
unique up to reversal of the block sequence. We also answer a question of the same authors: for
every $n\ge4$, the type with block lengths $1,2,1,\dots,1$ has the second largest number of vertex
sequences, and this number is more than half of the largest one. For even $n$ the result follows from the theorem of
Niven and de~Bruijn on permutations with a prescribed descent set. For odd $n$ the proof combines
results of Ehrenborg and Mahajan on the descent statistic with a convexity property of the
sequence $E_n/n!$, where $E_n$ are the Euler numbers.
\end{abstract}

\begin{keyword}
transitive tournament \sep oriented Hamiltonian path \sep antidirected path \sep
descent set \sep alternating permutation \sep Euler number
\MSC[2020] 05C20 \sep 05C30 \sep 05A05 \sep 05A20
\end{keyword}

\end{frontmatter}

\section{Introduction}

A \emph{tournament} is an orientation of a complete graph. An \emph{oriented path} is an
orientation of a path, and its \emph{blocks} are its maximal directed subpaths. The \emph{type} of
an oriented path records the lengths of its blocks in order. A path is \emph{antidirected} if each
of its blocks has exactly one arc. Which oriented Hamiltonian paths every tournament contains is a
classical question, studied by Gr\"unbaum~\cite{Grunbaum}, Rosenfeld~\cite{Rosenfeld},
Thomason~\cite{Thomason} and Havet and Thomass\'e~\cite{HavetThomasse}. A natural next question is
how many Hamiltonian paths of each type a tournament contains. El~Sahili and
Ghazo~Hanna~\cite{ESGH2023} proved that reversing all the arcs of a tournament does not change the
number of its Hamiltonian paths isomorphic to a given oriented path. For the question above, the transitive
tournament $\TT_n$, with vertex set $[n]=\{1,\dots,n\}$ and arcs $i\to j$ for $i<j$, is the natural
starting point. El~Sahili and Ghazo~Hanna~\cite{ESGH2022} introduced a recursively defined
\emph{path-function} that counts the Hamiltonian paths of a given type in $\TT_n$. El~Sahili and
Abi~Aad~\cite{EAA} studied the parity of these numbers. They also observed that counting
antidirected Hamiltonian paths of $\TT_n$ amounts to counting alternating permutations, that is,
permutations whose ascents and descents alternate, and they used André's results on these
permutations~\cite{Andre1881}.

El~Sahili and Ghazo~Hanna conjectured which type of Hamiltonian path occurs most often in
$\TT_n$ when paths are counted as subgraphs~\cite[Conjecture~13]{ESGH2022}. According to the
conjecture, it is the antidirected path when $n$ is even, and the path whose blocks have lengths
$1,2,1,1,\dots,1$ when $n$ is odd.
In this paper we prove this conjecture (Theorem~\ref{thm:main}), and we show that these
maximizers are unique up to reversal of the block sequence. We also prove two observations which
they made from computed values, and which they asked about in general (Theorem~\ref{thm:second}).

\paragraph{Runs up and down} A Hamiltonian path of $\TT_n$, read from one of its
ends, is a permutation of $[n]$, and the type of the path records the lengths of the increasing
and decreasing runs of this permutation. Such runs are a classical subject in
statistics~\cite{DavidBarton,LeveneWolfowitz,Wolfowitz}. Counting paths as subgraphs amounts to
counting a run pattern and its time reversal (the pattern of the sequence read backwards) as one.
Our main result therefore gives the most likely run pattern of a sequence of independent
observations from a continuous distribution, when a pattern and its time reversal are counted as
one. It is unique up to exchanging rises and falls (see the paragraph after Theorem~\ref{thm:fF}).

\paragraph{Organization} Section~\ref{sec:defs} contains the definitions, the conjecture and the
main result, together with a discussion of what is known and what is new. Section~\ref{sec:tools}
collects the known results that we use. These are two results of Ehrenborg and Mahajan on the
descent statistic, the theorem of Niven and de~Bruijn, a formula of Ehrenborg and a series
for the Euler numbers. Section~\ref{sec:convex} contains the new part of the proof. There we
prove, from a convexity property of the sequence $E_n/n!$, where $E_n$ are the Euler numbers, that
for odd $n$ the antidirected path is not the most frequent. The main results are proved in
Section~\ref{sec:proof}, and
Section~\ref{sec:concl} contains concluding remarks and a question.

\section{Definitions and the main result}\label{sec:defs}

A \emph{composition} of $N$ is a sequence $\alpha=(a_1,\dots,a_l)$ of positive integers with sum
$N$, and $l$ is its number of \emph{parts}. Its reverse is $\alpha^{*}=(a_l,\dots,a_1)$, and $\alpha$
is a \emph{palindrome} if $\alpha^{*}=\alpha$. Repeated parts are written with exponents, for
example $(1,2,1^{3})=(1,2,1,1,1)$.

Let $\alpha=(a_1,\dots,a_l)$ be a composition of $n-1$. We write $P(\alpha)=P(a_1,\dots,a_l)$ for
the oriented path whose blocks, in order, have lengths $a_1,\dots,a_l$, the first block being
forward and the directions alternating. It is the \emph{type} of the paths with these blocks. Two
paths are equal if they have the same set of arcs, so a path read from its other end is the same
path.

\begin{definition}\label{def:counts}
Let $\alpha=(a_1,\dots,a_l)$ be a composition of $n-1$. A sequence $(v_1,\dots,v_n)$ of the
vertices of $\TT_n$ is a \emph{vertex sequence of type $P(\alpha)$} if the first $a_1$ arcs
$v_iv_{i+1}$ are forward ($v_i<v_{i+1}$), the next $a_2$ are backward ($v_i>v_{i+1}$), the next
$a_3$ forward, and so on. Let $\F(\alpha)$ be the number of such sequences, and let $f(\alpha)$ be
the number of Hamiltonian paths of $\TT_n$ (sets of arcs) which, read from at least one end, are
vertex sequences of type $P(\alpha)$.
\end{definition}

The path-function of El~Sahili and Ghazo~Hanna is defined in~\cite[Section~3]{ESGH2022} by a
recursion. The number $\F(\alpha)$ satisfies the same recursion, which is obtained by deleting the
vertex $1$ from a vertex sequence, as in the proof of~\cite[Theorem~4]{ESGH2022}. So $\F$ is their
path-function.

\paragraph{Euler numbers} An \emph{ascent} of a permutation $\sigma$ of $[n]$ is an index $i<n$ with
$\sigma(i)<\sigma(i+1)$, and a \emph{descent} is an index $i<n$ with $\sigma(i)>\sigma(i+1)$. The set of
descents is the \emph{descent set} of $\sigma$. A permutation $\sigma$ of $[n]$ is \emph{alternating} if
$\sigma(1)<\sigma(2)>\sigma(3)<\sigma(4)>\cdots$, that is, if it starts with an ascent and ascents and descents
alternate. For $n\ge0$ let $E_n$ be the number of alternating permutations of $[n]$, with
$E_0=E_1=1$, and write $e_m=E_m/m!$. The first values are
$E_2,\dots,E_9=1,2,5,16,61,272,1385,7936$. For even $n$ these are the secant numbers, the
coefficients of $\sec x$, which go back to Euler~\cite{Euler1755}. For odd $n$ they are the tangent
numbers. André proved
that alternating permutations are counted by these coefficients~\cite{Andre1881}, that is,
\[
\sum_{m\ge0}e_mx^m=\sec x+\tan x .
\]
Following the usual convention in combinatorics~\cite{StanleyAlt}, we call all the numbers $E_n$
Euler numbers. They are also called up-down, zigzag or André numbers.

Let $\alpha=(a_1,\dots,a_l)$ be a composition of $n-1$. Given a vertex sequence $(v_1,\dots,v_n)$ of $\TT_n$, we call the arc joining $v_i$ and $v_{i+1}$
its \emph{$i$-th arc}, and we let $\sigma$ be the permutation of $[n]$ defined by $\sigma(i)=v_i$.
Then $i$ is an ascent of $\sigma$ exactly when the $i$-th arc is forward, and $i$ is a descent of
$\sigma$ exactly when the $i$-th arc is backward. The $i$-th arc lies in an even-numbered block
exactly when $i$ belongs to
\[
\{a_1+1,\dots,a_1+a_2\}\cup\{a_1+a_2+a_3+1,\dots,a_1+a_2+a_3+a_4\}\cup\cdots.
\]
Hence $\F(\alpha)$ is the number of permutations of $[n]$ whose descent set is this set. For $\alpha=(1^{n-1})$ this set is $\{2,4,6,\dots\}\cap[n-1]$, the descent set of the alternating
permutations of $[n]$. In particular $\F(1^{n-1})=E_n$.

\begin{lemma}[Complement and reversal]\label{lem:sym}
For a composition $\alpha=(a_1,\dots,a_l)$ of $n-1$, let $\F^{-}(\alpha)$ be the number of
sequences of the vertices of $\TT_n$ whose first $a_1$ arcs are backward, the next $a_2$ forward,
the next $a_3$ backward, and so on. Then $\F^{-}(\alpha)=\F(\alpha)$ and
$\F(\alpha^{*})=\F(\alpha)$.
\end{lemma}

\begin{proof}
Let $c$ be the function on $[n]$ defined by $c(v)=n+1-v$. Replacing every vertex $v$ of a
sequence by $c(v)$ exchanges forward and backward arcs, so it is a bijection between the
sequences counted by $\F(\alpha)$ and those counted by $\F^{-}(\alpha)$. Reading a vertex sequence
of type $P(\alpha)$ backwards gives a sequence with block lengths $\alpha^{*}$, whose first block is
forward or backward. In both cases the number of such sequences is $\F(\alpha^{*})$, by the first
statement. Hence $\F(\alpha^{*})=\F(\alpha)$.
\end{proof}

\begin{theorem}[El~Sahili and Ghazo~Hanna~{\cite[Theorem~4]{ESGH2022}}]\label{thm:fF}
For every composition $\alpha$ of $n-1$ with $l$ parts,
\[
f(\alpha)=\begin{cases}\F(\alpha)/2, & \text{if $l$ is even and $\alpha$ is a palindrome},\\
\F(\alpha), & \text{otherwise.}\end{cases}
\]
\end{theorem}

\begin{proof}
Every path counted by $f(\alpha)$ is the arc set of one or two vertex sequences of type
$P(\alpha)$: the path read from either end. Reading a vertex sequence of type $P(\alpha)$
backwards reverses the block lengths. When $l$ is odd, the first block of the reversed sequence is
backward, so it is never a vertex sequence of type $P(\alpha)$. When $l$ is even, the first block
of the reversed sequence is forward, and the reversed sequence has type $P(\alpha)$ exactly when
$\alpha$ is a palindrome.
\end{proof}

In particular $f(\alpha)\le\F(\alpha)$ always.

\paragraph{Probability of a run pattern} If $X_1,\dots,X_n$ are independent observations from a continuous
distribution, all $n!$ orderings of their values are equally likely. Hence the probability that
the sequence first rises $a_1$ times, then falls $a_2$ times, and so on, is $\F(a_1,\dots,a_l)/n!$.
Reading the sequence backwards, from $X_n$ to $X_1$, gives another run pattern, which we call
the \emph{time reversal} of the first. By Lemma~\ref{lem:sym} and Theorem~\ref{thm:fF}, the
probability that the sequence follows the pattern $(a_1,\dots,a_l)$ or its time reversal is
$2f(a_1,\dots,a_l)/n!$. Indeed, if the pattern differs from its time reversal, the two events are disjoint,
each has probability $\F(a_1,\dots,a_l)/n!$, and $f=\F$. Otherwise the two events coincide and
$f=\F/2$. Hence $f(a_1,\dots,a_l)$ is largest exactly when this
probability is largest. In other words, maximizing $f$ finds the most likely run pattern when a
pattern and its time reversal are counted as one. By Lemma~\ref{lem:sym}, a pattern that starts
with a fall is exactly as likely as the pattern with the same run lengths that starts with a rise.
So it suffices to consider patterns that start with a rise.

\paragraph{The conjecture} In~\cite{ESGH2022} types are written with signs, which also record the
direction of the first block. Replacing every vertex $v$ by $c(v)=n+1-v$, as in the proof of
Lemma~\ref{lem:sym}, turns the paths whose first block is backward into the paths with the same
block lengths whose first block is forward, so it suffices to consider types whose first block is forward. In this
notation, the conjecture made by El~Sahili and Ghazo~Hanna reads as follows.

\pagebreak[3]\begin{samepage}
\begin{conjecture}[El~Sahili and Ghazo~Hanna~{\cite[Conjecture~13]{ESGH2022}}]\label{conj}
For every composition $\alpha$ of $n-1$,
\begin{itemize}
\item If $n$ is even, then $f(1^{n-1})\ge f(\alpha)$.
\item If $n$ is odd, then $f(1,2,1^{n-4})\ge f(\alpha)$.
\end{itemize}
\end{conjecture}
\end{samepage}

The type $P(1^{n-1})$ is the antidirected Hamiltonian path. When $n$ is odd it has an even number of
blocks and its block sequence is a palindrome, so every such path has this type when read from
either end. This is why it is counted only half as often (Theorem~\ref{thm:fF}), and why for odd $n$ it
is not the most frequent type. We prove the conjecture in the following stronger form.

\begin{theorem}\label{thm:main}
Let $n\ge4$.
\begin{enumerate}
\item[(a)] If $n$ is even, then $f(\alpha)\le f(1^{n-1})=E_n$ for every composition $\alpha$ of
$n-1$, with equality only for $\alpha=(1^{n-1})$.
\item[(b)] If $n$ is odd, then $f(\alpha)\le f(1,2,1^{n-4})=M_n$ for every composition $\alpha$ of
$n-1$, with equality only for $\alpha=(1,2,1^{n-4})$ and $\alpha=(1^{n-4},2,1)$, where
\[
M_n=\binom{n}{2}E_{n-2}-nE_{n-1}+E_n .
\]
\end{enumerate}
In particular, Conjecture~\ref{conj} holds for every $n\ge4$.
\end{theorem}

For $n=2$ there is only one type. For $n=3$ the type $(1,2,1^{n-4})$ is not defined, so the odd
case of the conjecture is meaningful only for $n\ge5$. When $n=3$, the types $(2)$ and $(1,1)$
both give one path.

El~Sahili and Ghazo~Hanna based their conjecture on computed values of $\F$. For $3\le N\le18$ they
observed that among the compositions of $N$ the largest value of $\F$ is $\F(1^{N})$, that the next
largest is $\F(1,2,1^{N-3})$, and that $\F(1,2,1^{N-3})>\F(1^{N})/2$. They asked whether these
properties hold for every $N$~\cite[Section~5]{ESGH2022}. The first one is the theorem of Niven and
de~Bruijn (Theorem~\ref{thm:ND}). The next theorem shows that the other two also hold.

\begin{theorem}\label{thm:second}
Let $N\ge3$.
\begin{enumerate}
\item[(i)] For every composition $\alpha\ne(1^{N})$ of $N$, $\F(\alpha)\le\F(1,2,1^{N-3})$, with
equality only for $\alpha=(1,2,1^{N-3})$ and $\alpha=(1^{N-3},2,1)$.
\item[(ii)] $\F(1^{N})/2<\F(1,2,1^{N-3})<\F(1^{N})$.
\end{enumerate}
\end{theorem}

\paragraph{What is known and what is new} Part~(a) is not new: it follows at once from the
theorem of Niven~\cite{Niven} and de~Bruijn~\cite{deBruijn}, or from~\cite[Theorem~3.10]{EM}, on
permutations with a prescribed descent set, together with the counting rule of El~Sahili and Ghazo~Hanna
(Theorem~\ref{thm:fF}). We include it for completeness. For part~(b) the proof has three steps.
The first two are results of Ehrenborg and Mahajan~\cite{EM}: splitting a block increases the
number of vertex sequences (Lemma~\ref{lem:split}), and among the types with one block of length
$2$ and all other blocks of length $1$, the largest value of $\F$ is attained at $(1,2,1^{n-4})$ and
its reverse (Theorem~\ref{thm:EM55}). The third step
shows that $2M_n>E_n$, that is, $f(1,2,1^{n-4})>f(1^{n-1})$ for odd $n$. The formula for $M_n$ in
Theorem~\ref{thm:main} is a special case of a formula of Ehrenborg~\cite[Corollary~3.1]{Ehrenborg2002}.
The asymptotic results of~\cite{Ehrenborg2002} give $M_n/E_n\to1-\pi/2+\pi^2/8\approx0.663$. Since
this limit exceeds $1/2$, these results already imply $2M_n>E_n$, and hence part~(b), for all
sufficiently large odd $n$. What is new here is twofold. First, we connect these results with the
conjecture, which they settle for even $n$ and for all sufficiently large odd $n$. Second, we prove
$2M_n>E_n$ for \emph{every} $n\ge4$. This inequality is equivalent to
$E_n/n!-2E_{n-1}/(n-1)!+E_{n-2}/(n-2)!>0$. We prove the latter by writing the left side as an
explicit series (Lemma~\ref{lem:convex}). For odd $n$ all terms of this series are positive.

\section{Known results on the descent statistic and Euler numbers}\label{sec:tools}

\paragraph{Lists} Ehrenborg and Mahajan~\cite{EM} encode a set $S\subseteq[N]$ by its
\emph{list}, the lengths of the maximal runs of consecutive elements of $[N]$ that lie all in $S$
or all outside $S$. They study the \emph{descent statistic} of $S$, which is the number of
permutations of $[N+1]$ with descent set $S$. Take $n=N+1$ and match each index $i\in[N]$ with the $i$-th arc of a vertex
sequence of $\TT_n$, as in Section~\ref{sec:defs}. Then $S$ is the set of indices of the backward
arcs, and the runs are exactly the blocks. So a list is a composition, and the descent statistic of
$S$ is $\F$ of its list. (If $1\notin S$, the first block consists of forward arcs and the descent
statistic is $\F$ directly. If $1\in S$, the first block consists of backward arcs, the descent
statistic is $\F^{-}$, and Lemma~\ref{lem:sym} applies.) A set and its complement have the same list
and the same descent statistic. So the descent statistic of a list is well defined, and we write
it as $\F$ of the list throughout. For lists $L_1$ and $L_2$ of the same size, their weaker preorder is $L_1\ge L_2$ if and only if
$\F(L_1)\ge\F(L_2)$, and $L_1>L_2$ means $\F(L_1)>\F(L_2)$~\cite[Definition~3.4]{EM}. For every list $L$ of size $N$,
they define an array $R(L)$ of $N+1$ nonnegative integers whose sum is $\F(L)$~\cite[pp.~115 and~117]{EM}.
Their stronger preorder is $L_1\succeq L_2$ if and only if $R(L_1)$ is entrywise at least
$R(L_2)$, and $L_1\succ L_2$ means $L_1\succeq L_2$ and $L_1\ne L_2$~\cite[Definition~3.4]{EM}. By~\cite[Lemma~3.6]{EM}, $L_1\succ L_2$
implies $L_1>L_2$, that is, $\F(L_1)>\F(L_2)$.

Ehrenborg and Mahajan state the next lemma as $(\gamma,p,q,\delta)\succ(\gamma,p+q,\delta)$, for
arbitrary, possibly empty, lists $\gamma$ and $\delta$. As explained above, this implies the strict
inequality for $\F$.

\begin{lemma}[Ehrenborg and Mahajan~{\cite[Lemma~3.9]{EM}}]\label{lem:split}
For compositions $\gamma,\delta$, possibly empty, and positive integers $p,q$,
\[
\F(\gamma,p,q,\delta)>\F(\gamma,p+q,\delta).
\]
\end{lemma}

The next theorem is due to Niven~\cite{Niven} and de~Bruijn~\cite{deBruijn}, in the language of
descent sets. Ehrenborg and Mahajan~\cite[Theorem~3.10]{EM} note that it follows by repeated
application of their Lemma~3.9 (our Lemma~\ref{lem:split}). We write out this argument.

\begin{theorem}[Niven~\cite{Niven}, de~Bruijn~\cite{deBruijn}]\label{thm:ND}
Let $N\ge1$. For every composition $\alpha\ne(1^{N})$ of $N$, $\F(\alpha)<\F(1^{N})$.
\end{theorem}

\begin{proof}
Since $\alpha\ne(1^{N})$, it has a part $p\ge2$. Splitting this part into $(1,p-1)$ gives a
composition of $N$ with one more part, and by Lemma~\ref{lem:split} it strictly increases $\F$.
Repeating this, we reach $(1^{N})$ after finitely many steps.
\end{proof}

The next theorem is a special case of~\cite[Corollary~5.5]{EM}. The compositions $(2,1^{N-2})$ and
$(1^{N-2},2)$ in it are covered there (see the examples
before~\cite[Theorem~5.4]{EM}).

\begin{theorem}[Ehrenborg and Mahajan~{\cite[Corollary~5.5]{EM}}]\label{thm:EM55}
Let $N\ge4$. Among the compositions $(1^{i},2,1^{j})$ with $i,j\ge0$ and $i+j=N-2$, the value of
$\F$ is largest exactly at $(1,2,1^{N-3})$ and $(1^{N-3},2,1)$.
\end{theorem}

The next theorem is due to Ehrenborg~\cite[Corollary~3.1]{Ehrenborg2002}, who derives it from a
generating function.

\begin{theorem}[Ehrenborg~{\cite[Corollary~3.1]{Ehrenborg2002}}]\label{thm:ehr}
Let $j\ge0$ and $n\ge j+3$. Then
\[
\F(1^{j},2,1^{n-j-3})=\sum_{i=0}^{j+1}(-1)^{j+1-i}\binom{n}{i}E_iE_{n-i}.
\]
\end{theorem}

For $j\ge0$ let
\[
x_j=\frac{2\,(-1)^{j}}{(2j+1)\,\pi}.
\]
The next formula is well known. We use it in the form given by Ehrenborg, Levin and Readdy.

\begin{lemma}[Ehrenborg, Levin and Readdy~{\cite[Corollary~4.2]{ELR}}]\label{lem:andre}
For every $m\ge1$,
\[
e_m=2\sum_{j\ge0}x_j^{\,m+1}.
\]
\end{lemma}

\section{\texorpdfstring{The inequality $2M_n>E_n$}{The inequality 2Mn > En}}\label{sec:convex}

This section contains the new part of the proof. For every $n\ge4$ let
$M_n=\binom{n}{2}E_{n-2}-nE_{n-1}+E_n$, as in Theorem~\ref{thm:main}. We first show that
$M_n=\F(1,2,1^{n-4})$, and then prove that $2M_n>E_n$ by means of a convexity property of the
sequence $e_n=E_n/n!$.

\begin{corollary}\label{cor:an}
For every $n\ge4$,
\[
\F(1,2,1^{n-4})=M_n\qquad\text{and}\qquad 2M_n-E_n=n!\,\big(e_n-2e_{n-1}+e_{n-2}\big).
\]
\end{corollary}

\begin{proof}
Take $j=1$ in Theorem~\ref{thm:ehr}. Since $E_0=E_1=E_2=1$, the three terms of the sum are
$E_n$, $-nE_{n-1}$ and $\binom{n}{2}E_{n-2}$, so $\F(1,2,1^{n-4})=M_n$. Moreover
$2M_n-E_n=n(n-1)E_{n-2}-2nE_{n-1}+E_n$, and dividing by $n!$ gives the second identity.
\end{proof}

\begin{lemma}\label{lem:convex}
For every $n\ge3$,
\[
e_n-2e_{n-1}+e_{n-2}=2\sum_{j\ge0}x_j^{\,n-1}(1-x_j)^2>0 .
\]
\end{lemma}

\begin{proof}
Since $n-2\ge1$, Lemma~\ref{lem:andre} applies to $e_n$, $e_{n-1}$ and $e_{n-2}$. The three series
converge absolutely, because the exponents $n+1$, $n$ and $n-1$ are at least $2$. Adding them term by
term and using $x_j^{\,n+1}-2x_j^{\,n}+x_j^{\,n-1}=x_j^{\,n-1}(1-x_j)^2$ gives the identity.

If $n$ is odd, then $n-1$ is even, so every term of the series is positive.

If $n=4$, the left side equals $5/24-2/3+1/2=1/24$. Let $n\ge6$ be even, and let
$r=2/\pi$, so that $0<r<2/3$. The terms with even $j$ are positive, and the term with $j=0$ is
$r^{n-1}(1-r)^2>r^{n-1}/9$. The terms with odd $j$ are negative. For these $j$ we have
$|x_j|=r/(2j+1)\le r/3<2/9$, so $(1-x_j)^2<(11/9)^2<3/2$. Hence the sum of
their absolute values is less than
\[
\frac32\,r^{n-1}\sum_{j\ge1}\frac{1}{(2j+1)^{n-1}}
\le\frac32\,r^{n-1}\cdot\frac{1}{3^{\,n-3}}\sum_{j\ge1}\frac{1}{(2j+1)^{2}}
<\frac32\cdot\frac1{27}\cdot\frac14\,r^{n-1}=\frac1{72}\,r^{n-1}.
\]
Here we used $n-3\ge3$ and $\sum_{j\ge1}(2j+1)^{-2}=\pi^2/8-1<1/4$, which holds because
$\pi^2<10$. Since $1/72<1/9$, the sum of the series is positive.
\end{proof}

The inequality of Lemma~\ref{lem:convex} says that the sequence $(e_n)$ is strictly convex: each
term lies strictly below the average of its two neighbours, that is,
$e_{n-1}<(e_{n-2}+e_n)/2$ for every $n\ge3$. Together with Corollary~\ref{cor:an} it
gives the inequality we need.

\begin{proposition}\label{prop:key}
For every $n\ge4$, $2M_n>E_n$.
\end{proposition}

\begin{proof}
By Corollary~\ref{cor:an}, $2M_n-E_n=n!\,(e_n-2e_{n-1}+e_{n-2})$, and this is positive by
Lemma~\ref{lem:convex}.
\end{proof}

\section{Proofs of the main results}\label{sec:proof}

\begin{proof}[Proof of Theorem~\ref{thm:second}]
(i) Let $\alpha\ne(1^{N})$ be a composition of $N$. Then $\alpha$ has at most $N-1$ parts.

Suppose first that $\alpha$ has exactly $N-1$ parts. Then exactly one part equals $2$ and the others
equal $1$, so $\alpha=(1^{i},2,1^{j})$ with $i+j=N-2$. For $N\ge4$ the claim is
Theorem~\ref{thm:EM55}. For $N=3$ the only such compositions are $(1,2)$ and $(2,1)$, which are
reverses of each other, and the claim follows from Lemma~\ref{lem:sym}.

Suppose now that $\alpha$ has at most $N-2$ parts. As long as the current composition has fewer
than $N-1$ parts, it has a part $p\ge3$ or two parts equal to $2$. We split such a part $p$
into $(p-1,1)$, or one part $2$ into $(1,1)$. Each split adds one part and, by
Lemma~\ref{lem:split}, strictly increases $\F$. After finitely many splits we reach a composition
$\alpha'$ with exactly $N-1$ parts, and $\F(\alpha)<\F(\alpha')\le\F(1,2,1^{N-3})$ by the first case.

(ii) Let $n=N+1\ge4$. Then $\F(1^{N})=E_n$, and $\F(1,2,1^{N-3})=M_n$ by Corollary~\ref{cor:an}. The
first inequality is Proposition~\ref{prop:key}, and the second one is Theorem~\ref{thm:ND}.
\end{proof}

\begin{proof}[Proof of Theorem~\ref{thm:main}]
Let $N=n-1$ and let $\alpha$ be a composition of $N$.

\emph{(a) $n$ even.} Then $N$ is odd, so $(1^{N})$ has an odd number of parts and
$f(1^{N})=\F(1^{N})=E_n$ by Theorem~\ref{thm:fF}. If $\alpha\ne(1^{N})$, then
$f(\alpha)\le\F(\alpha)<\F(1^{N})$ by Theorem~\ref{thm:ND}.

\emph{(b) $n$ odd.} Then $n\ge5$, so $N\ge4$ is even. The compositions $(1,2,1^{N-3})$ and
$(1^{N-3},2,1)$ have $N-1$ parts, which is an odd number. By Theorem~\ref{thm:fF},
Lemma~\ref{lem:sym} and Corollary~\ref{cor:an}, both satisfy $f=\F=M_n$.

If $\alpha=(1^{N})$, then $\alpha$ is a palindrome with an even number of parts, so
$f(\alpha)=E_n/2<M_n$ by Theorem~\ref{thm:fF} and Proposition~\ref{prop:key}. If $\alpha$ is any
other composition, then $f(\alpha)\le\F(\alpha)\le M_n$ by Theorem~\ref{thm:second}(i), and the
second inequality is strict unless $\alpha$ is $(1,2,1^{N-3})$ or $(1^{N-3},2,1)$. This proves~(b).

Finally, Conjecture~\ref{conj} for $n\ge4$ is the inequality part of~(a) and~(b). The cases
$n\le3$ were discussed after Theorem~\ref{thm:main}.
\end{proof}

\begin{remark}
The margin in the inequality $M_n>E_n/2$ is large. In Lemma~\ref{lem:andre} the term with $j=0$
dominates as $m\to\infty$, so $e_{n-1}/e_n\to\pi/2$ and $e_{n-2}/e_n\to\pi^2/4$. Since
$M_n/E_n=1-e_{n-1}/e_n+e_{n-2}/(2e_n)$, it follows that
\[
\frac{M_n}{E_n}\to1-\frac{\pi}{2}+\frac{\pi^2}{8}\approx0.663 .
\]
Thus $M_n$ exceeds $f(1^{N})=E_n/2$ by about $32.6\%$ for large odd $n$.
\end{remark}

\section{Concluding remarks}\label{sec:concl}

We proved Conjecture~\ref{conj} for every $n\ge4$, together with the uniqueness of the maximizers up
to reversal. We first restated the results of Niven and de~Bruijn and of Ehrenborg and Mahajan on
descent sets in terms of vertex sequences, and then passed from vertex sequences to paths by
Theorem~\ref{thm:fF}. For even $n$ the conjecture then follows from the theorem of Niven and
de~Bruijn. For odd $n$ we also needed the inequality $2M_n>E_n$, which we proved
for every $n\ge4$ from the convexity of the sequence $E_n/n!$. We also answered the question of
El~Sahili and Ghazo~Hanna about the second largest value of $\F$ (Theorem~\ref{thm:second}).

We end with a question. For which tournaments other than $\TT_n$ can the most frequent type of
Hamiltonian path be determined?

\section*{Funding}
This research did not receive any specific grant from funding agencies in the public, commercial, or
not-for-profit sectors.

\section*{Declaration of competing interest}
The author declares that he has no known competing financial interests or personal relationships that
could have appeared to influence the work reported in this paper.

\section*{Data availability}
No data was used for the research described in the article.

\section*{Declaration of generative AI and AI-assisted technologies in the manuscript preparation
process}
During the preparation of this work, the author used Claude (Anthropic) as an assistant, mainly to
search the literature, to connect the problem with known results and adapt them to its setting, and to
draft the text. After using this tool, the author reviewed and edited the content as needed and takes
full responsibility for the content of the published article.


\begin{thebibliography}{99}

\bibitem{Grunbaum}
B. Gr\"unbaum, Antidirected Hamiltonian paths in tournaments, J. Comb. Theory Ser. B 11 (1971) 249--257.
\url{https://doi.org/10.1016/0095-8956(71)90035-9}.

\bibitem{Rosenfeld}
M. Rosenfeld, Antidirected Hamiltonian paths in tournaments, J. Comb. Theory Ser. B 12 (1972) 93--99.
\url{https://doi.org/10.1016/0095-8956(72)90035-4}.

\bibitem{Thomason}
A. Thomason, Paths and cycles in tournaments, Trans. Am. Math. Soc. 296 (1986) 167--180.
\url{https://doi.org/10.1090/S0002-9947-1986-0837805-6}.

\bibitem{HavetThomasse}
F. Havet, S. Thomass\'e, Oriented Hamiltonian paths in tournaments: a proof of Rosenfeld's conjecture, J. Comb. Theory Ser. B 78 (2000) 243--273.
\url{https://doi.org/10.1006/jctb.1999.1945}.

\bibitem{ESGH2023}
A. El~Sahili, Z. Ghazo~Hanna, About the number of oriented Hamiltonian paths and cycles in tournaments, J. Graph Theory 102 (2023) 684--701.
\url{https://doi.org/10.1002/jgt.22894}.

\bibitem{ESGH2022}
A. El~Sahili, Z. Ghazo~Hanna, Counting Hamiltonian paths in transitive tournaments, preprint, 2022, arXiv:2207.11510.
\url{https://doi.org/10.48550/arXiv.2207.11510}.

\bibitem{EAA}
A. El~Sahili, M. Abi~Aad, Parity of paths in tournaments, Discrete Math. 343 (2020) 111695.
\url{https://doi.org/10.1016/j.disc.2019.111695}.

\bibitem{Andre1881}
D. Andr\'e, Sur les permutations altern\'ees, J. Math. Pures Appl. (3) 7 (1881) 167--184.

\bibitem{DavidBarton}
F.N. David, D.E. Barton, Combinatorial Chance, Griffin, London, 1962.

\bibitem{LeveneWolfowitz}
H. Levene, J. Wolfowitz, The covariance matrix of runs up and down, Ann. Math. Stat. 15 (1944) 58--69.
\url{https://doi.org/10.1214/aoms/1177731314}.

\bibitem{Wolfowitz}
J. Wolfowitz, Asymptotic distribution of runs up and down, Ann. Math. Stat. 15 (1944) 163--172.
\url{https://doi.org/10.1214/aoms/1177731281}.

\bibitem{Euler1755}
L. Euler, Institutiones Calculi Differentialis, Academia Imperialis Scientiarum, St.~Petersburg, 1755.

\bibitem{StanleyAlt}
R.P. Stanley, A survey of alternating permutations, in: R.A. Brualdi, S. Hedayat, H. Kharaghani, G.B. Khosrovshahi, S. Shahriari (Eds.), Combinatorics and Graphs, Contemp. Math., vol. 531, American Mathematical Society, Providence, RI, 2010, pp. 165--196.
\url{https://doi.org/10.1090/conm/531/10466}.

\bibitem{Niven}
I. Niven, A combinatorial problem of finite sequences, Nieuw Arch. Wiskd. (3) 16 (1968) 116--123.

\bibitem{deBruijn}
N.G. de~Bruijn, Permutations with given ups and downs, Nieuw Arch. Wiskd. (3) 18 (1970) 61--65.

\bibitem{EM}
R. Ehrenborg, S. Mahajan, Maximizing the descent statistic, Ann. Comb. 2 (1998) 111--129.
\url{https://doi.org/10.1007/BF01608482}.

\bibitem{Ehrenborg2002}
R. Ehrenborg, The asymptotics of almost alternating permutations, Adv. Appl. Math. 28 (2002) 421--437.
\url{https://doi.org/10.1006/aama.2001.0790}.

\bibitem{ELR}
R. Ehrenborg, M. Levin, M.A. Readdy, A probabilistic approach to the descent statistic, J. Comb. Theory Ser. A 98 (2002) 150--162.
\url{https://doi.org/10.1006/jcta.2001.3233}.

\end{thebibliography}
\end{document}